\documentclass[11pt,a4paper]{article}
\date{}

\usepackage{amsmath,amssymb,amsthm,mathtools}
\usepackage{indentfirst}
\usepackage{enumitem,needspace}
\usepackage{cite}
\usepackage{xcolor}
\usepackage[hypertexnames=false,colorlinks=true,linkcolor=blue,
  anchorcolor=blue,citecolor=blue,urlcolor=blue]{hyperref}
\numberwithin{equation}{section}
\newtheorem{thm}{Theorem}[section]

\newtheorem{lem}[thm]{Lemma}

\theoremstyle{definition}

\newtheorem{rem}[thm]{Remark}
\allowdisplaybreaks[4]
\hypersetup{
  pdftitle={Least energy sign-changing solutions for nonlinear Schrodinger equations with a critical Hardy potential},
  pdfauthor={Chen Yang, Shubin Yu, Chun-Lei Tang}
}

\begin{document}
\pagenumbering{arabic}

\title{\bfseries
Least energy sign-changing solutions for nonlinear Schr\"odinger equations with a critical Hardy potential\footnote{Supported by National Natural Science Foundation of China (No. 12371120).}
}
\author{{Chen Yang\textsuperscript{1},\ Shubin Yu\textsuperscript{2},\ Chun-Lei Tang\textsuperscript{1,}\footnote{Corresponding author.\newline
\indent\,\,\,
E-mail addresses: yangchenok@email.swu.edu.cn (C. Yang), yshubin168@email.swu.edu.cn (S. Yu),
\newline\indent\,\,\,\ \mbox{tangcl@swu.edu.cn} (C.-L. Tang).}}\\
{\small \textsuperscript{1}\emph{School of Mathematics and Statistics, Southwest University, Chongqing {\rm400715},}}\\
{\small \emph{People's Republic of China}}\\
{\small \textsuperscript{2}\emph{Chongqing Key Laboratory of Group {\rm\&} Graph Theories and Applications,}}\\
\emph{\small{Chongqing University of
Arts and Sciences, Chongqing {\rm402160},}}\\
\emph{\small{People's Republic of China}}
}
\maketitle
\baselineskip 17pt

{\bfseries Abstract}: In this paper, we focus on the following nonlinear Schr\"odinger equation with a Hardy potential
\[
 -\Delta u+V(x)u-\frac{\mu}{|x|^2}u=|u|^{p-2}u
 \ \text{in }\mathbb R^N\setminus\{0\},
\]
where $N\ge3$, $2<p<2N/(N-2)$, $\mu>0$ and $V\in L^\infty(\mathbb R^N)$ is $\mathbb Z^N$-periodic with positive essential infimum.
In the critical case $\mu=\mu_H:=(N-2)^2/4$, the energy functional associated with the above equation is defined on $X^1(\mathbb R^N)$, which is the completion of $H^1(\mathbb R^N)$ under the norm induced by the quadratic part of the functional.
Based on this setting, we establish a variational framework for the study of sign-changing solutions.
By using the nodal Nehari set, we obtain a least energy sign-changing solution in $X^1(\mathbb R^N)$ with exactly two nodal domains.
Moreover, the nodal level $d$ satisfies $2c<d<c+c_\infty<2c_\infty$, where $c$ and $c_\infty$ are the ground state energies of the problems with and without the Hardy term, respectively.



\section{Introduction and main results}\label{sec:introduction}

We consider the nonlinear Schr\"odinger equation
\begin{equation}\label{eq:problem}
 -\Delta u+V(x)u-\frac{\mu}{|x|^2}u=|u|^{p-2}u
 \ \text{in }\mathbb R^N\setminus\{0\},
\end{equation}
where $N\ge3$, $2<p<2^*:=2N/(N-2)$, $\mu>0$ is the Hardy coefficient and $V:\mathbb R^N\to\mathbb R$ is a periodic potential.
Equation \eqref{eq:problem} arises from standing waves $\Psi(t,x)=e^{-i\lambda t}u(x)$ with $\lambda\in\mathbb R$ of
\[
 i\partial_t\Psi=-\Delta\Psi+(V(x)+\lambda)\Psi
 -\frac{\mu}{|x|^2}\Psi-|\Psi|^{p-2}\Psi,
 \ (t,x)\in\mathbb R\times(\mathbb R^N\setminus\{0\}).
\]
The Schr\"odinger equation appears in many physical models, such as in nonlinear optics, where propagation of light through periodic optical structures with localized singular defect potentials
has been intensively studied, see~\cite{BGS2013,HW2004} and references therein.
The inverse-square potential $\frac{1}{|x|^2}$ is commonly referred to as the Hardy potential, and it arises in quantum mechanics and molecular physics \cite{FLS1971,FT2006,FMT2007}.

Let $\mu_H:=(N-2)^2/4$ be the best constant in the classical Hardy inequality.
In the subcritical case $0<\mu<\mu_H$, nonlinear Schr\"odinger equations
with a Hardy potential have been extensively studied.
For instance, if $V\equiv1$ in \eqref{eq:problem}, the authors in \cite{MNN2021,YZZ2026} established the uniqueness of positive radial solutions.
For the nonlinearities of Berestycki--Lions type,
Li, Li and Tang~\cite{LLT2021} proved the existence of a positive radial
ground state, and Zhou~\cite{Zhou2024} obtained infinitely many radial solutions.
In the periodic case, Guo and Mederski~\cite{GM2016} used the
Nehari--Pankov manifold to prove that
\eqref{eq:problem} admits a ground state in $H^1(\mathbb R^N)$, whose
energy is strictly less than the ground state energy of the problem with $\mu=0$.
On the other hand, Deng, Gao and Zhang~\cite{DGZ2007} obtained radial solutions with exactly $k$ nodes for problem \eqref{eq:problem} with critical Sobolev growth in $\mathbb R^N$.
In particular, Hirano and Shioji~\cite{HS2008} proved
that \eqref{eq:problem} possesses a least energy sign-changing solution and an odd sign-changing solution in $H^1(\mathbb R^N)$.

In the critical case $\mu=\mu_H$, the natural norm
is not equivalent to the classical one in $H^1(\mathbb R^N)$.
Then define the space \(X^1(\mathbb R^N)\) as the completion of \(H^1(\mathbb R^N)\) with respect to this norm,
which was first independently introduced by Suzuki~\cite{Suzuki2016} and Trachanas and Zographopoulos~\cite{TZ2015}.
For $V\equiv1$ and $\mu=\mu_H$, Mukherjee, Nam and Nguyen~\cite{MNN2021}
proved the existence and uniqueness of a positive radial solution of
\eqref{eq:problem} in $X^1(\mathbb R^N)$ and established a sharp
Hardy--Gagliardo--Nirenberg inequality.
Recently, Bieganowski and Strzelecki~\cite{BS2025} discussed the nonlinear scalar field equation
\[
 -\Delta u-\frac{\mu_H}{|x|^2}u=g(u)
 \ \text{in }\mathbb R^N\setminus\{0\}.
\]
Under Berestycki--Lions type conditions on $g$, they obtained the existence of a nontrivial solution.
In addition, if $g$ is odd and $N\geq4$, they prove the existence of at least one nonradial solution.
In the subsequent work, they in~\cite{BS2026} obtained infinitely many
radial solutions for $N\ge3$ and infinitely many nonradial solutions for $N=4$ or $N\ge6$.
In the case of periodic potentials, Bieganowski, Konysz and
Secchi~\cite{BKS2026} considered the nonlinear Schr\"odinger equation
\[
 -\Delta u+V(x)u-\frac{\mu_H}{|x|^2}u=f(x,u)
 \ \text{in }\mathbb R^N\setminus\{0\},
\]
where $f$ is $\mathbb Z^N$-periodic with respect to $x\in\mathbb R^N$ and satisfies the growth
and monotonicity assumptions.
Assume that $V(x)$ satisfies the following condition
\begin{itemize}
\item [$(V)$] $V\in L^\infty(\mathbb R^N)$, $V$ is $\mathbb Z^N\text{-periodic in }x\in\mathbb R^N$ and
$V_0:=\operatorname{ess\,inf}_{x\in\mathbb R^N}V(x)>0$,
\end{itemize}
they established the
existence of a ground state by using a profile decomposition in $X^1(\mathbb R^N)$.
In particular, their result is applicable to $f(x,u)=|u|^{p-2}u$ with $2<p<2^*$.

Motivated by \cite{HS2008,BKS2026}, it is natural to ask
whether \eqref{eq:problem} admits a least energy sign-changing solution
in $X^1(\mathbb R^N)$ when $\mu=\mu_H$ and $(V)$ holds.
The aim of this paper is to give an affirmative answer to this question.
To this end, we work in the space \(X^1(\mathbb R^N)\) as the completion of \(H^1(\mathbb R^N)\) with respect to the norm given by
\[
 \|u\|^2:=\int_{\mathbb R^N}
 \left(|\nabla u|^2+\left(V(x)-\frac{\mu_H}{|x|^2}\right)u^2\right)
 \mathrm{d}x.
\]
By Frank's inequality~\cite[Theorem~1.2]{Frank} and the Sobolev embedding,
$X^1(\mathbb R^N)$ embeds continuously into $L^p(\mathbb R^N)$. For simplicity,
we denote the $L^q(\mathbb R^N)$ norm by $|u|_q$, $1<q<\infty$.
For $\mu=\mu_H$, the energy functional associated with \eqref{eq:problem}
is given by
\[
 J(u):=\frac12\|u\|^2-\frac1p|u|_p^p,\ u\in X^1(\mathbb R^N).
\]
The functional $J$ is of class $C^1$ and for any $u,\varphi\in X^1(\mathbb R^N)$,
\[
 J'(u)\varphi=\langle u,\varphi\rangle
 -\int_{\mathbb R^N}|u|^{p-2}u\varphi\mathrm{d}x,
\]
where $\langle\cdot,\cdot\rangle$ denotes the scalar product associated
with $\|\cdot\|$. Then the critical points of $J$ are the weak
solutions of \eqref{eq:problem} with $\mu=\mu_H$.

Before stating our main result, we introduce some notations.
The Nehari manifold associated with $J$ and the corresponding least
energy level are defined by
\[
 \mathcal N:=\{u\in X^1(\mathbb R^N)\setminus\{0\}:J'(u)u=0\}
 \ \text{and}\ c:=\inf_{u\in\mathcal N}J(u).
\]
For $u\in X^1(\mathbb R^N)$, set $u^+:=\max\{u,0\}$ and $u^-:=\min\{u,0\}$, then $u^\pm\in X^1(\mathbb R^N)$, see Lemma~\ref{lem:truncation} for the details.
The nodal Nehari set and the corresponding least energy level are given by
\[
 \mathcal M:=\{u\in X^1(\mathbb R^N):u^\pm\ne0,\ J'(u)u^+=J'(u)u^-=0\}
 \ \text{and}\ d:=\inf_{u\in\mathcal M}J(u).
\]
Moreover, we introduce the limiting problem
\begin{equation}\label{eq:limiting-problem}
 -\Delta w+V(x)w=|w|^{p-2}w\ \text{in }\mathbb R^N.
\end{equation}
The energy functional associated with \eqref{eq:limiting-problem} is given by
\[
 J_\infty(w):=\frac12\int_{\mathbb R^N}
 \bigl(|\nabla w|^2+V(x)w^2\bigr)\mathrm{d}x-\frac1p|w|_p^p,
 \ w\in H^1(\mathbb R^N).
\]
Similarly, we define
\[
 \mathcal N_\infty:=\{w\in H^1(\mathbb R^N)\setminus\{0\}:J_\infty'(w)w=0\}
 \ \text{and}\ c_\infty:=\inf_{w\in\mathcal N_\infty}J_\infty(w).
\]

We are now in a position to state our main results.

\begin{thm}\label{thm:main}
Suppose that $N\ge3$, $2<p<2^*$, $\mu=\mu_H$ and $(V)$ holds.
Then
\begin{itemize}
\item [$(i)$] Problem~\eqref{eq:problem} admits a least energy sign-changing
solution $u\in\mathcal M$ with $J(u)=d$ and
\[
 2c<d<c+c_\infty<2c_\infty.
\]
\item [$(ii)$] The solution $u$ obtained in $(i)$ has exactly two nodal domains
in $\mathbb R^N\setminus\{0\}$.
\end{itemize}
\end{thm}

\begin{rem}
For $V\equiv1$, Theorem~\ref{thm:main}~$(i)$ extends some results of Hirano and Shioji~\cite{HS2008}
on the existence of least energy sign-changing solutions from $0<\mu<\mu_H$ to $\mu=\mu_H$.
In order to define the nodal Nehari set in $X^1(\mathbb R^N)$,
we need to consider the positive and negative parts of $u$ separately.
The usual argument in $H^1(\mathbb R^N)$ does
not apply directly since for $u\in X^1(\mathbb R^N)$, the integrals
$\int_{\mathbb R^N}|\nabla u|^2\mathrm{d}x$ and $\int_{\mathbb R^N}|x|^{-2}u^2\mathrm{d}x$ may both be infinite
(see~\cite[Section~2.1]{MNN2021}).
To overcome this difficulty, we set $u=|x|^{-(N-2)/2}v$, where $v$
belongs to the weighted Sobolev space $\mathcal H$ defined in
Section~\ref{sec:functional}.
In view of $u^\pm=|x|^{-(N-2)/2}v^\pm$, we apply the usual truncation
argument to $v$ in $\mathcal H$ and show that
the maps $u\mapsto u^\pm$ are continuous from $X^1(\mathbb R^N)$ into
itself and that $\langle u^+,u^-\rangle=0$, see Lemma~\ref{lem:truncation}.
It follows that $J(u)=J(u^+)+J(u^-)$ and
$J'(u)u^\pm=J'(u^\pm)u^\pm$.
\end{rem}

\begin{rem}
When $\mu=\mu_H$ and $V(x)$ satisfies the assumption $(V)$, in order to show that
$d=\inf_{u\in\mathcal M}J(u)$ is attained, we establish the crucial strict inequality
\[
 d<c+c_\infty,
\]
which ensures the compactness of minimizing sequences for $d$.
In this regard, we apply the periodicity of $V(x)$, the exponential decay
estimates in Lemma~\ref{lem:decay} and the fact that the Hardy potential
decays like $|x|^{-2}$ at infinity, see Lemma~\ref{lem:strict} below.
\end{rem}

The remainder of this paper is organized as follows. In Section~\ref{sec:functional},
we introduce the variational framework and prove some preliminary results.
Section~\ref{sec:nodal} is devoted to establishing the estimate of level $d$ and the existence of a least energy sign-changing solution with exactly two nodal domains, i.e., Theorem~\ref{thm:main} is obtained.

\section{Variational framework and preliminary results}\label{sec:functional}

In this section, we recall the variational framework for \eqref{eq:problem}
with $\mu=\mu_H$ and give some preliminary results needed in the proof
of Theorem~\ref{thm:main}. We begin with the classical Hardy inequality
\begin{equation}\label{eqn:Hardy-inequality-critical}
 \mu_H\int_{\mathbb R^N}\frac{u^2}{|x|^2}\mathrm{d}x
 \le \int_{\mathbb R^N}|\nabla u|^2\mathrm{d}x\ \mbox{for}\ N\geq3,
 \ u\in H^1(\mathbb R^N),
\end{equation}
where $\mu_H=(N-2)^2/4$ is the best constant. It follows from
\eqref{eqn:Hardy-inequality-critical} that the quadratic form
\[
 \xi(u):=\int_{\mathbb R^N}
 \left(|\nabla u|^2-\frac{\mu_H}{|x|^2}u^2\right)\mathrm{d}x
\]
is nonnegative on $H^1(\mathbb R^N)$.
Following~\cite{TZ2015}, we define a norm on $H^1(\mathbb R^N)$ by
\[
 \|u\|_{X^1}^2:=\xi(u)+|u|_2^2.
\]
However, $H^1(\mathbb R^N)$ is not complete with respect to this norm. We denote by $X^1(\mathbb R^N)$ the completion
of $H^1(\mathbb R^N)$ with respect to $\|\cdot\|_{X^1}$.
For simplicity, we write $X^1$ for $X^1(\mathbb R^N)$.
The norm $\|\cdot\|$ on $X^1$ satisfies
\begin{equation}\label{eq:Xnorm}
 \|u\|^2=\xi(u)+\int_{\mathbb R^N}V(x)u^2\mathrm{d}x,
 \ u\in H^1(\mathbb R^N).
\end{equation}
Under assumption $(V)$, the norms $\|\cdot\|$ and $\|\cdot\|_{X^1}$ are equivalent.
Indeed, setting $|V|_\infty:=\operatorname*{ess\,sup}_{x\in\mathbb R^N}|V(x)|$, we have
\begin{equation}\label{eq:normequiv}
 \min\{1,V_0\}\|u\|_{X^1}^2
 \le\|u\|^2
 \le\max\{1,|V|_\infty\}\|u\|_{X^1}^2.
\end{equation}

According to Frank's inequality~\cite[Theorem~1.2]{Frank}, the following embedding holds.

\begin{lem}\label{lem:embedding}
For every $2\le q<2^*$, the embedding $X^1\hookrightarrow L^q(\mathbb R^N)$
is continuous and the embedding
$X^1\hookrightarrow L^q_{\mathrm{loc}}(\mathbb R^N)$ is compact.
\end{lem}

For the limiting problem \eqref{eq:limiting-problem}, we equip
$H^1(\mathbb R^N)$ with the norm
\[
 \|w\|_\infty^2:=\int_{\mathbb R^N}
 \bigl(|\nabla w|^2+V(x)w^2\bigr)\mathrm{d}x,
\]
which is equivalent to the usual Sobolev norm $\|w\|_{H^1}=(|\nabla w|_2^2+|w|_2^2)^{1/2}$ due to the assumption $(V)$.
We next recall the Brezis--Lieb lemma.

\begin{lem}[\!\!{\cite[Theorem~1]{BL}}]\label{lem:BL}
Let $\{z_n\}$ be a bounded sequence in $L^p(\mathbb R^N)$ such that
$z_n\to z$ a.e. in $\mathbb R^N$. Then $z\in L^p(\mathbb R^N)$ and
\[
 |z_n|_p^p=|z_n-z|_p^p+|z|_p^p+o(1).
\]
If $z_n\rightharpoonup z$ in $X^1$,
\[
 \|z_n\|^2=\|z_n-z\|^2+\|z\|^2+o(1).
\]
Similarly, if $z_n\rightharpoonup z$ in $H^1(\mathbb R^N)$, then
\[
 \|z_n\|_\infty^2
 =\|z_n-z\|_\infty^2+\|z\|_\infty^2+o(1).
\]
\end{lem}

To study the positive and negative parts of functions in $X^1$, we
shall use the following representation of the Hardy quadratic form.
Let $\mathcal H$ denote the completion of $C_c^\infty(\mathbb R^N)$
with respect to the norm $\|\cdot\|_{\mathcal H}$.
By~\cite[Lemma~2.1]{TZ2015}, $\mathcal H$ is the weighted Sobolev space of all
$v\in H^1_{\mathrm{loc}}(\mathbb R^N\setminus\{0\})$ such that
\[
 \|v\|_{\mathcal H}^2:=\int_{\mathbb R^N}|x|^{2-N}
 \bigl(|\nabla v|^2+v^2\bigr)\mathrm{d}x<\infty.
\]

\begin{lem}[{\!\!\cite[Section 2]{TZ2015}}]\label{lem:groundtransform}
The space $X^1$ is the isometric space to $\mathcal H$ under the
transformation $u=|x|^{-(N-2)/2}v$, i.e.,
\[
 \|u\|_{X^1}=\|v\|_{\mathcal H}\ \text{for every }v\in\mathcal H.
\]
Moreover,
\begin{equation}\label{eq:groundtransform-norm}
 \|u\|^2=\int_{\mathbb R^N}|x|^{2-N}\bigl(|\nabla v|^2+Vv^2\bigr)\mathrm{d}x,
\end{equation}
and $C_c^\infty(\mathbb R^N\setminus\{0\})$ is dense in $X^1$.
\end{lem}

We now use Lemma~\ref{lem:groundtransform} to prove the continuity of the mappings
$u\mapsto u^\pm$ on $X^1$.

\begin{lem}\label{lem:truncation}
Let $u\in X^1$, $u^+=\max\{u,0\}$ and $u^-=\min\{u,0\}$.
Then $u^\pm\in X^1$ and the maps $u\mapsto u^\pm$ are continuous from
$X^1$ to itself. Moreover,
\begin{equation}\label{eq:signsplitting}
 \langle u^+,u^-\rangle=0\ \mbox{and}
 \ \|u\|^2=\|u^+\|^2+\|u^-\|^2.
\end{equation}
Then
\begin{equation}\label{eq:Jsigns}
 J(u)=J(u^+)+J(u^-)\ \mbox{and}\ J'(u)u^\pm=\|u^\pm\|^2-|u^\pm|_p^p.
\end{equation}
\end{lem}

\begin{proof}
Let $u=|x|^{-(N-2)/2}v$ with $v\in\mathcal H$. By \cite[Lemmas~7.6--7.7]{GT}, we have
\[
 \nabla v^\pm=\mathbf1_{\{\pm v>0\}}\nabla v,
 \ \|v^\pm\|_{\mathcal H}\le\|v\|_{\mathcal H}\ \mbox{and}\ \nabla v=0\ \mbox{a.e. on}\ \{x\in\mathbb R^N: v(x)=0\},
\]
where $\mathbf 1_{\{\pm v>0\}}$ denotes the characteristic function of \(\{\pm v>0\}\).
In view of $u^\pm=|x|^{-(N-2)/2}v^\pm$,
it follows from Lemma~\ref{lem:groundtransform} that $u^\pm\in X^1$ and \eqref{eq:signsplitting} holds.

Letting $v_n\to v$ in $\mathcal H$ as $n\to\infty$, there exists
a subsequence, still denoted by $\{v_n\}$, such that $v_n(x)\to v(x)$
a.e. in $\mathbb R^N$ as $n\to\infty$. Then by the dominated convergence theorem, we obtain
\[
 \|v_n^+-v^+\|_{\mathcal H}^2
 \le2\|v_n-v\|_{\mathcal H}^2+2\int_{\mathbb R^N}|x|^{2-N}
   |\mathbf1_{\{v_n>0\}}-\mathbf1_{\{v>0\}}|^2|\nabla v|^2\mathrm{d}x\to0\ \mbox{as}\ n\to\infty.
\]
Namely, $v_n^+\to v^+$ in $\mathcal H$ as $n\to\infty$. Using $v_n^-=v_n-v_n^+$, we deduce that
$v_n^\pm\to v^\pm$ in $\mathcal H$ as $n\to\infty$.
Since every subsequence of $\{v_n^\pm\}$ has a further subsequence converging to $v^\pm$ in $\mathcal H$, the same convergence holds for the whole sequence as $n\to\infty$.
Combining Lemma~\ref{lem:groundtransform} and \eqref{eq:normequiv}, the continuity of $u\mapsto u^\pm$ in $X^1$ is obtained, which implies \eqref{eq:Jsigns} holds by the definition of $J$.
\end{proof}

In the following, we establish some properties of cut-off
functions which will be used in the energy estimates.
Meanwhile, we mention that the notation $C$ denotes a positive constant, which might be changed from line to line and even in the same line.

\begin{lem}\label{lem:multiplier}
Let $\psi:\mathbb R^N\to\mathbb R$ be a bounded and Lipschitz function. Then
for every $u\in X^1$, $\psi u,\psi^2u\in X^1$ and
\begin{equation}\label{eq:multiplier}
 \|\psi u\|^2
 =\langle u,\psi^2u\rangle+\int_{\mathbb R^N}|\nabla\psi|^2u^2\mathrm{d}x.
\end{equation}
If $\theta,\eta$ are Lipschitz functions such that $\theta^2+\eta^2=1$, then
\begin{equation*}
 \|\theta u\|^2+\|\eta u\|^2
 =\|u\|^2+\int_{\mathbb R^N}\bigl(|\nabla\theta|^2+|\nabla\eta|^2\bigr)u^2\mathrm{d}x.
\end{equation*}
\end{lem}

\begin{proof}
For $v\in\mathcal H$, a direct calculation gives
\begin{equation}\label{eq:weighted-multiplier-bound}
\begin{aligned}
 \|\psi v\|_{\mathcal H}^2
 &\le2|\psi|_\infty^2\int_{\mathbb R^N}|x|^{2-N}|\nabla v|^2\mathrm{d}x
 +(2|\nabla\psi|_\infty^2+|\psi|_\infty^2)
       \int_{\mathbb R^N}|x|^{2-N}v^2\mathrm{d}x\\
 &\le C\|v\|_{\mathcal H}^2.
\end{aligned}
\end{equation}
Let $u\in X^1$ and $u=|x|^{-(N-2)/2}v$.
Since $\psi$ is bounded and Lipschitz, \eqref{eq:weighted-multiplier-bound}
and Lemma~\ref{lem:groundtransform} imply that $\psi u,\psi^2u\in X^1$.
By \eqref{eq:groundtransform-norm}, we get
\begin{align*}
 \|\psi u\|^2
 &=\int_{\mathbb R^N}|x|^{2-N}\left(\nabla v\cdot\nabla(\psi^2v)
 +V\psi^2v^2+|\nabla\psi|^2v^2\right)\mathrm{d}x\\*
 &=\langle u,\psi^2u\rangle+\int_{\mathbb R^N}|\nabla\psi|^2u^2\mathrm{d}x.
\end{align*}
Applying \eqref{eq:multiplier} to $\theta$ and $\eta$ and using
$\theta^2+\eta^2=1$, we obtain
\begin{align*}
 \|\theta u\|^2+\|\eta u\|^2
 &=\|u\|^2
   +\int_{\mathbb R^N}(|\nabla\theta|^2+|\nabla\eta|^2)u^2\mathrm{d}x.\qedhere
\end{align*}
\end{proof}

For $R>0$ and $y\in\mathbb R^N$, let $B_R(y):=\{x\in\mathbb R^N:|x-y|<R\}$.
The following result shows that every $u\in X^1$ belongs to
$H^1(\mathbb R^N\setminus\overline{B_R(0)})$ for any $R>0$.

\begin{lem}\label{lem:exterior}
Let $\chi:\mathbb R^N\to\mathbb R$ be a bounded Lipschitz function. Suppose that $\chi=0$ on $B_r(0)$ for some $r>0$.
Then for every $u\in X^1$,
$\chi u\in H^1(\mathbb R^N)$ and $\|\chi u\|_{H^1}\le C\|u\|$.
\end{lem}

\begin{proof}
Let $u=|x|^{-(N-2)/2}v$ with $v\in\mathcal H$.
From $\chi=0$ on $B_r(0)$, we have
$\chi u\in H^1_{\mathrm{loc}}(\mathbb R^N)$ and
\[
 \nabla(\chi u)
 =|x|^{-(N-2)/2}\nabla(\chi v)-\frac{N-2}{2}|x|^{-(N+2)/2}x\chi v.
\]
Therefore, we can infer from Lemma \ref{lem:groundtransform}, \eqref{eq:normequiv} and
\eqref{eq:weighted-multiplier-bound} that
\begin{align*}
 |\nabla(\chi u)|_2^2
 &\le2\int_{\mathbb R^N}|x|^{2-N}|\nabla(\chi v)|^2\mathrm{d}x
      +2\mu_H\int_{|x|\ge r}|x|^{-N}|\chi v|^2\mathrm{d}x\\
 &\le2\|\chi v\|_{\mathcal H}^2
      +2\mu_Hr^{-2}\int_{\mathbb R^N}|x|^{2-N}|\chi v|^2\mathrm{d}x
 \le C\|u\|^2
\end{align*}
and
\[
|\chi u|_2^2
\le |\chi|_\infty^2|u|_2^2
\le V_0^{-1}|\chi|_\infty^2\|u\|^2.
\]
The proof is completed.
\end{proof}

A weak solution shall mean an element $u\in X^1$ satisfying $J'(u)\varphi=0$ for every $\varphi\in X^1$.
In particular, $u$ is a distributional solution of \eqref{eq:problem} in
$\mathbb R^N\setminus\{0\}$ if $J'(u)\varphi=0$ for all
$\varphi\in C_c^\infty(\mathbb R^N\setminus\{0\})$.
We now establish the following regularity and positivity properties.

\begin{lem}\label{lem:regularity}
Let $u\in X^1$ be a weak solution of \eqref{eq:problem}. Then
$u\in C^{1,\beta}_{\mathrm{loc}}(\mathbb R^N\setminus\{0\})$ for every
$0<\beta<1$. Moreover, if $u\ge0$ and $u\not\equiv0$, then $u>0$ in
$\mathbb R^N\setminus\{0\}$.
\end{lem}

\begin{proof}
Fix $x_0\in\mathbb R^N\setminus\{0\}$ and a ball $\Omega$ containing
$x_0$ such that $\overline\Omega\subset\mathbb R^N\setminus\{0\}$.
By Lemma~\ref{lem:exterior}, we get $u\in H^1(\Omega)$ and
\[
 -\Delta u=\mu_H|x|^{-2}u-V(x)u+|u|^{p-2}u
 \ \text{in }\Omega.
\]
Since $|x|^{-2}$ is bounded on $\Omega$ and
$V\in L^\infty(\mathbb R^N)$, we have
\[
 \bigl|\mu_H|x|^{-2}u-V(x)u+|u|^{p-2}u\bigr|
 \le C_\Omega(1+|u|^{p-2})(1+|u|).
\]
Moreover, it follows from $u\in L^{2^*}(\Omega)$ and $2<p<2^*$ that
\[
 \frac N2(p-2)<2^*\ \mbox{and}\ \int_\Omega |u|^{\frac N2(p-2)}\mathrm{d}x
 \le\int_\Omega(1+|u|^{2^*})\mathrm{d}x<\infty,
\]
which yield $1+|u|^{p-2}\in L^{N/2}(\Omega)$. By the Brezis--Kato lemma
\cite[Lemma~B.3]{Struwe2008}, we can deduce $u\in L^q_{\mathrm{loc}}(\Omega)$
for every $1<q<\infty$. Thus,
\[
 \mu_H|x|^{-2}u-V(x)u+|u|^{p-2}u
 \in L^q_{\mathrm{loc}}(\Omega),\ 1<q<\infty.
\]
According to the Calder\'on--Zygmund estimate \cite[Theorem~9.9]{GT} and Weyl's
lemma, we derive $u\in W^{2,q}_{\mathrm{loc}}(\Omega)$ for every
$1<q<\infty$. Let $q>N/(1-\beta)$ with $0<\beta<1$. Then by the Sobolev embedding theorem, $u\in C^{1,\beta}_{\mathrm{loc}}(\Omega)$.
Since $x_0$ is arbitrary, $u\in C^{1,\beta}_{\mathrm{loc}}(\mathbb R^N\setminus\{0\})$ for every
$0<\beta<1$.

If $u\ge0$ and $u\not\equiv0$,
\[
 -\Delta u+|V|_\infty u
 =\bigl(\mu_H|x|^{-2}+|V|_\infty-V+|u|^{p-2}\bigr)u\ge0
 \ \text{in }\mathbb R^N\setminus\{0\}.
\]
Since $\mathbb R^N\setminus\{0\}$ is connected, applying the strong maximum
principle \cite[Theorem~8.19]{GT} to $-u$ for the operator $\Delta-|V|_\infty$, we can obtain $u>0$ in
$\mathbb R^N\setminus\{0\}$.
\end{proof}

Recall that the Nehari manifolds associated with $J$ and
$J_\infty$ are given by
\[
 \mathcal N=\left\{u\in X^1\setminus\{0\}:\|u\|^2=|u|_p^p\right\}
 \ \text{and}\
 \mathcal N_\infty=\left\{w\in H^1(\mathbb R^N)\setminus\{0\}:
 \|w\|_\infty^2=|w|_p^p\right\},
\]
respectively. To determine the corresponding least energy levels
$c$ and $c_\infty$, we set
\[
 S:=\inf_{u\in X^1\setminus\{0\}}\frac{\|u\|^2}{|u|_p^2}\ \mbox{and}
 \ S_\infty:=\inf_{w\in H^1(\mathbb R^N)\setminus\{0\}}
                   \frac{\|w\|_\infty^2}{|w|_p^2}.
\]

\begin{lem}\label{lem:fibers}
For any $u\in X^1\setminus\{0\}$, there exists a unique $t>0$ such that
$tu\in\mathcal N$ and
\begin{equation}\label{eq:fiber}
 J(tu)=\max_{s>0}J(su)
 =\frac{p-2}{2p}\left(\frac{\|u\|^2}{|u|_p^2}\right)^{p/(p-2)}>0.
\end{equation}
The same conclusions hold for $J_\infty$ on $H^1(\mathbb R^N)$ and $\mathcal N_\infty$.
Moreover,
\begin{equation}\label{eq:levelsquotient}
 c=\frac{p-2}{2p} S^{p/(p-2)}\ \mbox{and}\ c_\infty=\frac{p-2}{2p} S_\infty^{p/(p-2)}.
\end{equation}
\end{lem}

\begin{proof}
For $u\in X^1\setminus\{0\}$, it is direct to compute that
\[
 \frac{d}{ds}J(su)=s\bigl(\|u\|^2-s^{p-2}|u|_p^p\bigr).
\]
Owing to $p>2$, the equation $\frac{d}{ds}J(su)=0$ has a unique positive
solution given by
\[
 s_0=\left(\frac{\|u\|^2}{|u|_p^p}\right)^{1/(p-2)}.
\]
In view of $J(su)\to0$ as $s\to0^+$ and $J(su)\to-\infty$ as $s\to\infty$, we deduce that $s_0$ is the unique global maximum point of $J(su)$.
For $s>0$, we see $J'(su)(su)=s\frac{d}{ds}J(su)$, which indicates
$su\in\mathcal N$ if and only if $s=s_0$. It follows from $s_0u\in\mathcal N$ that $s_0^2\|u\|^2=s_0^p|u|_p^p$. Then
\[
 J(s_0u)=\frac{p-2}{2p}s_0^2\|u\|^2
 =\frac{p-2}{2p}\left(\frac{\|u\|^2}{|u|_p^2}\right)^{p/(p-2)},
\]
i.e., \eqref{eq:fiber} is obtained.
The same argument also holds for $J_\infty$.

Following Lemma~\ref{lem:embedding} and the Sobolev embedding, we know
$0<S,S_\infty<\infty$.
Due to $s_0u\in\mathcal N$, we have $J(s_0u)\ge c$ for every
$u\in X^1\setminus\{0\}$. If $u\in\mathcal N$, then $s_0=1$ and $J(s_0u)=J(u)$.
Taking the infimum in \eqref{eq:fiber}, we infer
\[
 c=\inf_{u\in X^1\setminus\{0\}}\max_{s>0}J(su)
  =\frac{p-2}{2p} S^{p/(p-2)}.
\]
Similarly, we can derive $c_\infty=\frac{p-2}{2p} S_\infty^{p/(p-2)}$.
\end{proof}

\begin{lem}\label{lem:escape}
Let $\{v_n\}\subset X^1$ and suppose that $v_n\rightharpoonup0$ in $X^1$
as $n\to\infty$. Then
\begin{equation}\label{eq:escape}
 S_\infty|v_n|_p^2\le\|v_n\|^2+o(1)\ \text{as }n\to\infty.
\end{equation}
In particular, if $\{v_n\}\subset\mathcal N$, then
$\liminf_{n\to\infty}J(v_n)\ge c_\infty$.
\end{lem}
\begin{proof}
Due to $v_n\rightharpoonup0$ in $X^1$ as $n\to\infty$, $\{v_n\}$ is bounded
in $X^1$. For fixed $R>0$, we can derive from Lemma~\ref{lem:embedding} that
\[
 v_n\to0\ \text{in }L^p(B_R(0))
 \ \text{as }n\to\infty.
\]
Fix $R>1$ and choose smooth functions $\psi_1,\psi_2:\mathbb R^N\to[0,1]$ such that $\psi_1^2+\psi_2^2=1$,
$\psi_2=0$ on $B_R(0)$, $\psi_2=1$ on $\mathbb R^N\setminus B_{2R}(0)$ and
\[
 |\nabla\psi_1|^2+|\nabla\psi_2|^2\le\frac{C}{R^2},
\]
where $C>0$ is independent of $R$.
By Lemmas~\ref{lem:multiplier} and \ref{lem:exterior},
$\psi_1 v_n\in X^1$ and $\psi_2 v_n\in H^1(\mathbb R^N)$.
Using Lemma~\ref{lem:multiplier}, we obtain
\[
\begin{aligned}
 \|\psi_2 v_n\|^2
 &=\|v_n\|^2-\|\psi_1 v_n\|^2
   +\int_{B_{2R}(0)\setminus B_R(0)}
       \bigl(|\nabla\psi_1|^2+|\nabla\psi_2|^2\bigr)v_n^2\mathrm{d}x\\
 &\le\|v_n\|^2+\frac{C}{R^2}|v_n|_2^2.
\end{aligned}
\]
Since $\psi_2=0$ on $B_R(0)$ and $\{v_n\}$ is bounded in
$L^2(\mathbb R^N)$, we infer that
\begin{equation}\label{eqn:infty-norm-C}
 \|\psi_2 v_n\|_\infty^2
 =\|\psi_2 v_n\|^2
   +\mu_H\int_{\mathbb R^N}\frac{\psi_2^2v_n^2}{|x|^2}\mathrm{d}x
 \le\|v_n\|^2+\frac{C}{R^2}|v_n|_2^2
 \le\|v_n\|^2+\frac{C}{R^2},
\end{equation}
where $C>0$ is independent of $n$ and $R$.
For fixed $R>1$,
\[
 \bigl||v_n|_p-|\psi_2 v_n|_p\bigr|
 \le|(1-\psi_2)v_n|_p
 \le\left(\int_{B_{2R}(0)}|v_n|^p\mathrm{d}x\right)^{1/p}\rightarrow0
 \ \text{as }n\to\infty.
\]
Combining the boundedness of $\{v_n\}$ in $L^p(\mathbb R^N)$, we can get
$|\psi_2 v_n|_p^2=|v_n|_p^2+o(1)$ as $n\to\infty$.
By the definition of $S_\infty$ and \eqref{eqn:infty-norm-C},
\begin{align*}
 S_\infty|v_n|_p^2
 =S_\infty|\psi_2 v_n|_p^2+o(1)\le\|\psi_2 v_n\|_\infty^2+o(1)
 \le\|v_n\|^2+\frac{C}{R^2}+o(1).
\end{align*}
Letting $R\to\infty$, \eqref{eq:escape} holds.

Suppose that $\{v_n\}\subset\mathcal N$, we have $S\|v_n\|^{4/p}=S|v_n|_p^2\le\|v_n\|^2$.
Thus $\|v_n\|\ge S^{\frac{p}{2(p-2)}}$ and
\[
 |v_n|_p^p=\|v_n\|^2\ge S^{\frac{p}{p-2}}>0.
\]
Then using \eqref{eq:escape}, we can deduce
\[
 S_\infty\le\frac{\|v_n\|^2}{|v_n|_p^2}+o(1)
 =|v_n|_p^{p-2}+o(1)
 \ \text{as }n\to\infty.
\]
Note that $J(v_n)=\frac{p-2}{2p}|v_n|_p^p$ on $\mathcal N$, we conclude from
\eqref{eq:levelsquotient} that
\[
 \liminf_{n\to\infty}J(v_n)
 =\frac{p-2}{2p}\liminf_{n\to\infty}|v_n|_p^p
 \ge\frac{p-2}{2p} S_\infty^{p/(p-2)}=c_\infty.\qedhere
\]
\end{proof}

We conclude this section with the following result on the existence
of positive ground states for \eqref{eq:problem} and the limiting
problem \eqref{eq:limiting-problem}.

\begin{lem}\label{lem:ground}
There exist positive functions $u_0\in\mathcal N$ and
$w_0\in\mathcal N_\infty$ such that
\[
 J'(u_0)=0,\ J(u_0)=c\ \mbox{and}\ J_\infty'(w_0)=0,\ J_\infty(w_0)=c_\infty.
\]
Moreover, $0<c<c_\infty$.
\end{lem}
\begin{proof}
Following \cite[Theorem~1.1]{GM2016} and \cite[Theorem~1.1 and Section~5]{BKS2026}, it suffices to prove $u_0,w_0$ can be positive.
In view of Lemma~\ref{lem:truncation}, $|u|\in\mathcal N$ and $J(|u|)=J(u)$ for every $u\in\mathcal N$.
Hence $u_0\in\mathcal N$ can be chosen nonnegative.
Then by Lemma~\ref{lem:regularity}, we infer $u_0>0$ in
$\mathbb R^N\setminus\{0\}$. Similarly, the result holds for $w_0$.
\end{proof}

\section{Proof of Theorem~\ref{thm:main}}\label{sec:nodal}\label{sec:strict}

In this section, we prove Theorem~\ref{thm:main}.
Recall that $d=\inf_{u\in\mathcal M}J(u)$, where $\mathcal M$ is the nodal Nehari set.
First, we establish the exponential decay estimates
used to derive the strict inequality $d<c+c_\infty$, which is crucial
for the compactness of minimizing sequences.
To this end, we exploit a direct argument by Agmon~\cite{Agmon1979,Agmon1982}.

\begin{lem}\label{lem:decay}
Let $u\in X^1$ be a critical point of $J$, or let
$u\in H^1(\mathbb R^N)$ be a critical point of $J_\infty$.
Then there exist $\alpha,R_0>0$ such that
\begin{equation}\label{eq:weightedH1}
 \int_{\mathbb R^N\setminus B_{R_0+1}(0)}
 e^{2\alpha|x|}\bigl(|\nabla u|^2+u^2\bigr)\mathrm{d}x<\infty.
\end{equation}
Moreover,
\begin{equation}\label{eq:weightedLp}
 \int_{\mathbb R^N\setminus B_{R_0+1}(0)}
 e^{p\alpha|x|}|u|^p\mathrm{d}x<\infty.
\end{equation}
In particular, there exists $C>0$ such that
\begin{equation}\label{eq:tail}
 \int_{\mathbb R^N\setminus B_R(0)}
 \bigl(|\nabla u|^2+u^2+|u|^p\bigr)\mathrm{d}x\le Ce^{-2\alpha R}
 \ \text{for }R\ge R_0+1.
\end{equation}
\end{lem}
\begin{proof}
Choose a smooth function $\eta(x)$ such that $0\le\eta(x)\le1$,
$\eta(x)=0$ on $B_{R_0}(0)$ and $\eta(x)=1$ on
$\mathbb R^N\setminus B_{R_0+1}(0)$. For $L>R_0+1$, set
\[
 \eta_L(x)=\eta(x)e^{\alpha\min\{|x|,L\}}\ \mbox{with}\ 0<\alpha^2\le V_0/8.
\]
Since the function $x\mapsto\min\{|x|,L\}$ is Lipschitz continuous,
we have
\[
 \nabla\eta_L(x)
 =e^{\alpha\min\{|x|,L\}}\nabla\eta(x)
  +\alpha\eta_L(x)\frac{x}{|x|}\mathbf1_{B_L(0)}(x)
 \ \text{a.e. in }\mathbb R^N.
\]
Then $|\nabla\eta_L|_\infty\le e^{\alpha L}(|\nabla\eta|_\infty+\alpha)$.
Due to $\nabla(\eta_L^2)=2\eta_L\nabla\eta_L$,
we see
\[
 |\nabla(\eta_L^2)|_\infty
 \le2|\eta_L|_\infty|\nabla\eta_L|_\infty<\infty.
\]
Thus for fixed $L$, both $\eta_L$ and $\eta_L^2$ are bounded Lipschitz functions. Combining Lemma~\ref{lem:multiplier}, $\eta_L^2u\in X^1$. By the definition of $\eta_L$, we know $\eta_L=0$ on $B_{R_0}(0)$. Hence we can infer from
Lemma~\ref{lem:exterior} that $\eta_Lu\in H^1(\mathbb R^N)$.
Using the Hardy inequality \eqref{eqn:Hardy-inequality-critical}, we get
\[
 \mu_H\int_{\mathbb R^N}\frac{(\eta_Lu)^2}{|x|^2}\mathrm{d}x
 \le\int_{\mathbb R^N}|\nabla(\eta_Lu)|^2\mathrm{d}x<\infty.
\]
Note that
\begin{equation*}
 \|\eta_Lu\|^2
 =\int_{\mathbb R^N}\left(
     |\nabla(\eta_Lu)|^2
     -\mu_H\frac{(\eta_Lu)^2}{|x|^2}
     +V(x)(\eta_Lu)^2\right)\mathrm{d}x.
\end{equation*}
On the other hand, it follows from \eqref{eq:multiplier} with $\psi=\eta_L$ that
\[
 \|\eta_Lu\|^2
 =\langle u,\eta_L^2u\rangle
  +\int_{\mathbb R^N}|\nabla\eta_L|^2u^2\mathrm{d}x
 =\int_{\mathbb R^N}|u|^{p-2}(\eta_Lu)^2\mathrm{d}x
  +\int_{\mathbb R^N}|\nabla\eta_L|^2u^2\mathrm{d}x,
\]
where we have used the fact that $u\in X^1$ is a critical point of $J$.
Then we obtain
\begin{equation}\label{eq:agmonidentity}
 \int_{\mathbb R^N}\left(|\nabla(\eta_Lu)|^2+
      \left(V(x)-\frac{\mu_H}{|x|^2}\right)\eta_L^2u^2\right)\mathrm{d}x
 =\int_{\mathbb R^N}|u|^{p-2}(\eta_Lu)^2\mathrm{d}x
  +\int_{\mathbb R^N}|\nabla\eta_L|^2u^2\mathrm{d}x.
\end{equation}
In view of $\eta_Lu=0$ on $B_{R_0}(0)$ and H\"older's inequality,
\begin{equation}\label{eq:smalltailform}
 \int_{\mathbb R^N}|u|^{p-2}(\eta_Lu)^2\mathrm{d}x
 \le\left(\int_{\mathbb R^N\setminus B_{R_0}(0)}
           |u|^p\mathrm{d}x\right)^{(p-2)/p}|\eta_Lu|_p^2
 \le\frac14\bigl(|\nabla(\eta_Lu)|_2^2+V_0|\eta_Lu|_2^2\bigr)
\end{equation}
for sufficiently large $R_0$ and $L>R_0+1$.
Moreover,
\[
 \int_{\mathbb R^N}\left(V(x)-\frac{\mu_H}{|x|^2}\right)
      (\eta_Lu)^2\mathrm{d}x
 \ge\left(V_0-\frac{\mu_H}{R_0^2}\right)|\eta_Lu|_2^2
 \ge\frac{3V_0}{4}|\eta_Lu|_2^2.
\]
Together with \eqref{eq:agmonidentity}--\eqref{eq:smalltailform}, we obtain
\begin{equation}\label{eq:weighted-coercivity}
 \frac34|\nabla(\eta_Lu)|_2^2+\frac{V_0}{2}|\eta_Lu|_2^2
 \le\int_{\mathbb R^N}|\nabla\eta_L|^2u^2\mathrm{d}x.
\end{equation}
Owing to $\nabla\eta=0$ outside
$B_{R_0+1}(0)\setminus B_{R_0}(0)$, $L>R_0+1$ and Young's inequality, we deduce
\begin{equation*}
 \begin{aligned}
 \int_{\mathbb R^N}|\nabla\eta_L|^2u^2\mathrm{d}x
 &\le2e^{2\alpha(R_0+1)}
       \int_{B_{R_0+1}(0)\setminus B_{R_0}(0)}
          |\nabla\eta|^2u^2\mathrm{d}x
       +2\alpha^2|\eta_Lu|_2^2\\
 &\le C+\frac{V_0}{4}|\eta_Lu|_2^2,
 \end{aligned}
\end{equation*}
where $C$ is independent of $L$.
Then we derive from \eqref{eq:weighted-coercivity} that
\begin{equation}\label{eq:weighteduniform}
 \frac34|\nabla(\eta_Lu)|_2^2+\frac{V_0}{4}|\eta_Lu|_2^2\le C.
\end{equation}
For $x\in\mathbb R^N\setminus B_{R_0+1}(0)$, we have
$\eta_L=e^{\alpha\min\{|x|,L\}}$ and
$|\nabla\eta_L|\le\alpha\eta_L$. Hence
\[
 e^{2\alpha\min\{|x|,L\}}|\nabla u|^2
 =|\nabla(\eta_Lu)-u\nabla\eta_L|^2
 \le2|\nabla(\eta_Lu)|^2+2\alpha^2(\eta_Lu)^2
\]
a.e. on $\mathbb R^N\setminus B_{R_0+1}(0)$.
Then by \eqref{eq:weighteduniform}, we obtain
\[
 \int_{\mathbb R^N\setminus B_{R_0+1}(0)}
 e^{2\alpha\min\{|x|,L\}}\bigl(|\nabla u|^2+u^2\bigr)\mathrm{d}x
 \le2|\nabla(\eta_Lu)|_2^2+(1+2\alpha^2)|\eta_Lu|_2^2
 \le C,
\]
where $C$ is independent of $L$. By Fatou's lemma,
\[
 \int_{\mathbb R^N\setminus B_{R_0+1}(0)}
 e^{2\alpha|x|}\bigl(|\nabla u|^2+u^2\bigr)\mathrm{d}x
 \le\liminf_{L\to\infty}
 \int_{\mathbb R^N\setminus B_{R_0+1}(0)}
 e^{2\alpha\min\{|x|,L\}}\bigl(|\nabla u|^2+u^2\bigr)\mathrm{d}x\\
 \le C,
\]
which yields \eqref{eq:weightedH1}.
Following \eqref{eq:weighteduniform}, there holds
\[
 \int_{\mathbb R^N\setminus B_{R_0+1}(0)}
 e^{p\alpha\min\{|x|,L\}}|u|^p\mathrm{d}x
 \le|\eta_Lu|_p^p
 \le C\bigl(|\nabla(\eta_Lu)|_2^2+|\eta_Lu|_2^2\bigr)^{p/2}
 \le C,
\]
where $C$ is independent of $L$.
Similarly, utilizing Fatou's lemma, we get
\[
 \int_{\mathbb R^N\setminus B_{R_0+1}(0)}
 e^{p\alpha|x|}|u|^p\mathrm{d}x
 \le\liminf_{L\to\infty}
 \int_{\mathbb R^N\setminus B_{R_0+1}(0)}
 e^{p\alpha\min\{|x|,L\}}|u|^p\mathrm{d}x
 \le C.
\]
For $R\ge R_0+1$, it follows from \eqref{eq:weightedH1} that
\[
 \int_{\mathbb R^N\setminus B_R(0)}
       \bigl(|\nabla u|^2+u^2\bigr)\mathrm{d}x
 \le e^{-2\alpha R}
       \int_{\mathbb R^N\setminus B_R(0)}
       e^{2\alpha|x|}\bigl(|\nabla u|^2+u^2\bigr)\mathrm{d}x
 \le Ce^{-2\alpha R}.
\]
Similarly, \eqref{eq:weightedLp} yields
\[
 \int_{\mathbb R^N\setminus B_R(0)}|u|^p\mathrm{d}x
 \le e^{-p\alpha R}
       \int_{\mathbb R^N\setminus B_R(0)}e^{p\alpha|x|}|u|^p\mathrm{d}x
 \le Ce^{-p\alpha R}.
\]
In light of $p>2$, we derive
\[
 \int_{\mathbb R^N\setminus B_R(0)}
       \bigl(|\nabla u|^2+u^2+|u|^p\bigr)\mathrm{d}x
 \le C\bigl(e^{-2\alpha R}+e^{-p\alpha R}\bigr)
 \le Ce^{-2\alpha R}.
\]
For the critical point of $J_\infty$, the estimates \eqref{eq:weightedH1}--\eqref{eq:tail} hold in the same way.
\end{proof}

We next give a lower bound for $d$. In view of \eqref{eq:Jsigns},
the nodal Nehari set $\mathcal M$ can be written as
\[
 \mathcal M=\{u\in X^1:u^+\in\mathcal N,\ u^-\in\mathcal N\}.
\]

\begin{lem}\label{lem:nodal-level}
The nodal Nehari set $\mathcal M$ is nonempty and $0<2c\le d<\infty$.
\end{lem}
\begin{proof}
Choose nonzero functions $\varphi_1,\varphi_2\in
C_c^\infty(\mathbb R^N\setminus\{0\})$ such that $\varphi_1,\varphi_2\ge0$
and $\operatorname{supp}\varphi_1\cap\operatorname{supp}\varphi_2=\varnothing$.
Denote
\[
 s=\left(\frac{\|\varphi_1\|^2}{|\varphi_1|_p^p}\right)^{1/(p-2)}\ \mbox{and}\
 t=\left(\frac{\|\varphi_2\|^2}{|\varphi_2|_p^p}\right)^{1/(p-2)}.
\]
Let $u=s\varphi_1-t\varphi_2$, then $u\in X^1$, $u^+=s\varphi_1\ne0\ \mbox{and}\ u^-=-t\varphi_2\ne0$.
Moreover, we obtain
\[
 \|u^+\|^2
 =s^2\|\varphi_1\|^2=s^p|\varphi_1|_p^p=|u^+|_p^p\ \mbox{and}\ \|u^-\|^2
 =t^2\|\varphi_2\|^2=t^p|\varphi_2|_p^p=|u^-|_p^p,
\]
which indicate $u^+,u^-\in\mathcal N$. Hence $u\in\mathcal M$ and $d\le J(u)<\infty$.
Then owing to the definition of $\mathcal M$, we see
\[
 d=\inf_{u\in\mathcal M}\bigl(J(u^+)+J(u^-)\bigr)
 \ge2c>0.
\]
The proof is completed.
\end{proof}

Now, let $w\in H^1(\mathbb R^N)$ and $k\in\mathbb Z^N$. By the $\mathbb Z^N$-periodicity of $V$, we obtain
\begin{equation}\label{eq:periodic-invariance}
 \|w(\cdot-k)\|_\infty^2
 =\int_{\mathbb R^N}\bigl(|\nabla w(y)|^2+V(y+k)w(y)^2\bigr)\mathrm{d}y
 =\|w\|_\infty^2.
\end{equation}
Since $|w(\cdot-k)|_p=|w|_p$, it follows that
\[
 J_\infty(w(\cdot-k))=J_\infty(w).
\]
We shall use this translation invariance and the exponential decay estimates obtained in Lemma~\ref{lem:decay} to establish the upper bound for $d$.

\begin{lem}\label{lem:strict}
Under assumption $(V)$, there holds
\[
 d<c+c_\infty.
\]
\end{lem}
\begin{proof}
According to Lemma~\ref{lem:ground}, let $u_0$ and $w_0$ be positive ground states of
\eqref{eq:problem} and the limiting problem \eqref{eq:limiting-problem},
respectively.
Fix $\alpha>0$ such that
\eqref{eq:weightedH1}--\eqref{eq:tail} hold for both $u_0$ and $w_0$. Choose $\chi\in C_c^\infty(B_2(0))$ such that $0\le\chi\le1$ and $\chi=1$ on $B_1(0)$. For $R\in\mathbb N$, set $\chi_R(x)=\chi(x/R)$.
Then $\nabla\chi_R(x)=R^{-1}\nabla\chi(x/R)$ and $|\nabla\chi_R|\le C/R$
with $C$ independent of $R$. Let $y_R=(6R,0,\ldots,0)\in\mathbb Z^N$,
\[
 v_R=\chi_R u_0\ \mbox{and}\
 w_R(x)=\chi_R(x-y_R)w_0(x-y_R).
\]
Then
\begin{equation}\label{eqn:v-R-p-norm-u-0-p}
 \bigl||v_R|_p^p-|u_0|_p^p\bigr|
 =\int_{\mathbb R^N\setminus B_R(0)}(1-\chi_R^p)u_0^p\mathrm{d}x
 \le\int_{\mathbb R^N\setminus B_R(0)}u_0^p\mathrm{d}x.
\end{equation}
By Lemma~\ref{lem:multiplier}, we know $v_R,\chi_R^2u_0\in X^1$.
Using $J'(u_0)=0$ and \eqref{eq:multiplier} with $\psi=\chi_R$, we obtain
\[
 \|v_R\|^2
 =\int_{\mathbb R^N}\chi_R^2u_0^p\mathrm{d}x
  +\int_{\mathbb R^N}|\nabla\chi_R|^2u_0^2\mathrm{d}x.
\]
Noting that $\|u_0\|^2=|u_0|_p^p$, we derive
\begin{equation}\label{eqn:v-R-norm-u-0-norm}
 \bigl|\|v_R\|^2-\|u_0\|^2\bigr|
 \le \int_{\mathbb R^N\setminus B_R(0)}u_0^p\mathrm{d}x
     +\frac{C}{R^2}\int_{\mathbb R^N\setminus B_R(0)}u_0^2\mathrm{d}x.
\end{equation}
It follows from \eqref{eq:tail} and \eqref{eqn:v-R-p-norm-u-0-p}--\eqref{eqn:v-R-norm-u-0-norm} that
for $R$ sufficiently large,
\begin{equation}\label{eq:cutofferrors}
 \bigl|\|v_R\|^2-\|u_0\|^2\bigr|
 +\bigl||v_R|_p^p-|u_0|_p^p\bigr|\le Ce^{-2\alpha R}.
\end{equation}
Due to the definition of $w_R$, obviously $w_R\in H^1(\mathbb R^N)$. Similarly, combining \eqref{eq:periodic-invariance}, we infer that for $R$ sufficiently large,
\begin{equation}\label{eq:limiting-cutofferrors}
 \bigl|\|w_R\|_\infty^2-\|w_0\|_\infty^2\bigr|
 +\bigl||w_R|_p^p-|w_0|_p^p\bigr|\le Ce^{-2\alpha R},
\end{equation}
where $C>0$ is independent of $R$.
The support of $w_R$ lies in $\{x:4R\le |x|\le8R\}$.
Furthermore, $|w_R|_2^2=|\chi_R w_0|_2^2\to|w_0|_2^2>0$ as $R\to\infty$.
Thus for sufficiently large $R\in\mathbb N$, there holds
\begin{equation}\label{eq:hardygain}
 C^{-1}R^{-2}
 \le\int_{\mathbb R^N}\frac{w_R^2}{|x|^2}\mathrm{d}x
 \le CR^{-2},
\end{equation}
where $C\ge1$ is independent of $R$.

Following Lemma~\ref{lem:fibers}, there exist $t_R,s_R>0$ such that
$t_R v_R,s_R w_R\in\mathcal N$. Thus $\|t_Rv_R\|^2=|t_Rv_R|_p^p$.
In view of \eqref{eq:cutofferrors} and $\|u_0\|^2=|u_0|_p^p>0$, we have
$t_R^{p-2}=\|v_R\|^2/|v_R|_p^p\to1$ as $R\to\infty$.
By the definition of $J$,
\[
 J(t_Rv_R)-J(t_Ru_0)
 =\frac{t_R^2}{2}\bigl(\|v_R\|^2-\|u_0\|^2\bigr)
  -\frac{t_R^p}{p}\bigl(|v_R|_p^p-|u_0|_p^p\bigr).
\]
We can deduce from \eqref{eq:cutofferrors} and the boundedness of $t_R$ that
$|J(t_Rv_R)-J(t_Ru_0)|\le Ce^{-2\alpha R}$.
By \eqref{eq:fiber} and $u_0\in\mathcal N$, we have
$J(t_Ru_0)\le J(u_0)=c$. In addition, the lower bound $J(t_Rv_R)\ge c$ follows from $t_Rv_R\in\mathcal N$. Hence
\[
 c\le J(t_Rv_R)\le c+Ce^{-2\alpha R}
 \ \text{for sufficiently large }R.
\]
From $w_0\in\mathcal N_\infty$ and Lemma~\ref{lem:fibers},
we get $\max_{t>0} J_\infty(tw_0)=J_\infty(w_0)=c_\infty$. Combining \eqref{eq:limiting-cutofferrors},
\begin{equation}\label{eq:fibercutofferrors}
 \begin{aligned}
 \max_{t>0}J_\infty(tw_R)
 &=\frac{p-2}{2p}
   \left(\frac{\|w_R\|_\infty^2}{|w_R|_p^2}\right)^{p/(p-2)}\\
 &=\max_{t>0}J_\infty(tw_0)+O(e^{-2\alpha R})\\
 &=c_\infty+O(e^{-2\alpha R})
   \ \text{as }R\to\infty.
 \end{aligned}
\end{equation}
In view of $s_Rw_R\in\mathcal N$, obviously $\|s_Rw_R\|^2=|s_Rw_R|_p^p$.
Using \eqref{eqn:Hardy-inequality-critical}--\eqref{eq:Xnorm} and \eqref{eq:limiting-cutofferrors}--\eqref{eq:hardygain}, we obtain
\[
 s_R^{p-2}
 =\frac{\|w_R\|^2}{|w_R|_p^p}
 =\frac{\|w_R\|_\infty^2
       -\mu_H\displaystyle\int_{\mathbb R^N}|x|^{-2}w_R^2\mathrm{d}x}
       {|w_R|_p^p}
 \rightarrow1
 \ \text{as }R\to\infty,
\]
which signifies $s_R^2\ge1/2$ for sufficiently large $R$.
Then by \eqref{eq:hardygain} and \eqref{eq:fibercutofferrors}, we conclude that
\[
 \begin{aligned}
 J(s_R w_R)
 &=J_\infty(s_R w_R)
      -\frac{\mu_Hs_R^2}{2}
          \int_{\mathbb R^N}\frac{w_R^2}{|x|^2}\mathrm{d}x\\
 &\le c_\infty+Ce^{-2\alpha R}
       -CR^{-2},
 \end{aligned}
\]
where $C>0$ is independent of $R$.

Set $u_R=t_R v_R-s_R w_R$. Due to $v_R,w_R\ge0$ and
$\operatorname{supp}v_R\cap\operatorname{supp}w_R=\varnothing$, we see
$u_R^+=t_R v_R$ and $u_R^-=-s_R w_R$, i.e., $u_R\in\mathcal M$. Thus, following \eqref{eq:Jsigns},
\[
 d\le J(u_R)
 =J(t_R v_R)+J(s_R w_R)
 \le c+c_\infty+Ce^{-2\alpha R}
       -CR^{-2}<c+c_\infty
\]
for sufficiently large integers $R$. The proof is completed.
\end{proof}

The strict inequality in Lemma~\ref{lem:strict} allows us to
prove compactness of minimizing sequences on $\mathcal M$.

\begin{lem}\label{lem:compact}
Let $\{u_n\}\subset\mathcal M$ be a minimizing sequence for $d$,
that is, $J(u_n)\to d$ as $n\to\infty$.
Then, up to a subsequence, there exists $u\in\mathcal M$ such that
\[
u_n\to u \ \text{in }X^1\ \mbox{as}\ n\to\infty
\]
and $J(u)=d$.
\end{lem}
\begin{proof}
Let $\{u_n\}\subset\mathcal M$ satisfy $J(u_n)\to d$ as $n\to\infty$.
The definition of $\mathcal M$ indicates $u_n^\pm\in\mathcal N$, and hence
$\|u_n^\pm\|^2=|u_n^\pm|_p^p$. Together with \eqref{eq:Jsigns}, we obtain
\[
 J(u_n)=\frac12\|u_n\|^2-\frac1p|u_n|_p^p=\frac{p-2}{2p}\|u_n\|^2=\frac{p-2}{2p}|u_n|_p^p.
\]
Thus $\{u_n\}$ is bounded in $X^1$. Up to a subsequence, we have
$u_n\rightharpoonup u$ in $X^1$ as $n\to\infty$ for some $u\in X^1$. By Lemma~\ref{lem:embedding},
$u_n\to u$ in $L^p_{loc}(\mathbb R^N)$ and $u_n\to u$ a.e. in $\mathbb R^N$
as $n\to\infty$.
It follows from \eqref{eq:signsplitting} that $\|u_n^\pm\|\le\|u_n\|$.
Then there exist a subsequence and $v^\pm\in X^1$ such that
\[
u_n^\pm\rightharpoonup v^\pm\ \text{in }X^1\ \mbox{and}\ u_n^\pm\to v^\pm\ \text{in }L^p_{\mathrm{loc}}(\mathbb R^N)
\ \mbox{as}\ n\to\infty.
\]
Moreover, \(u_n\to u\) in \(L^p_{\mathrm{loc}}(\mathbb R^N)\) as $n\to\infty$ implies \(u_n^\pm\to u^\pm\) in \(L^p_{\mathrm{loc}}(\mathbb R^N)\) as $n\to\infty$. Thus \(v^\pm=u^\pm\) and
\[
u_n^\pm\rightharpoonup u^\pm \ \text{in }X^1
\ {\text{as }n\to\infty}.
\]

We first show that $u^+\ne0$ and $u^-\ne0$. Without loss of generality,
suppose by contradiction that \(u^+=0\). Due to \(u_n^+\rightharpoonup0\) in \(X^1\) as $n\to\infty$ and \(u_n^+\in\mathcal N\),
we can obtain from Lemma \ref{lem:escape} that
\[
\liminf_{n\to\infty}J(u_n^+)\ge c_\infty.
\]
On the other hand, \(u_n^-\in\mathcal N\) implies \(J(u_n^-)\ge c\). Thus,
\[
d=\lim_{n\to\infty}\bigl(J(u_n^+)+J(u_n^-)\bigr)\ge c_\infty+c,
\]
which contradicts Lemma~\ref{lem:strict}. Then \(u^+\neq0\). Similarly, \(u^-\neq0\).

Next, we claim that $\|u^\pm\|^2\le |u^\pm|_p^p$.
By Lemma~\ref{lem:BL} and $u_n^\pm\in\mathcal N$,
\begin{equation*}
 \|u^\pm\|^2-|u^\pm|_p^p
 =|u_n^\pm-u^\pm|_p^p-\|u_n^\pm-u^\pm\|^2+o(1)
 \ \text{as }n\to\infty.
\end{equation*}
If $\|u^+\|^2>|u^+|_p^p$, we directly have
$\liminf_{n\to\infty}|u_n^+-u^+|_p^p>0$.
Applying Lemma~\ref{lem:escape}, we derive
\[
\begin{aligned}
 S_\infty|u_n^+-u^+|_p^2
 &\le\|u_n^+-u^+\|^2+o(1)\\
 &=|u_n^+-u^+|_p^p+|u^+|_p^p-\|u^+\|^2+o(1)\\
 &\le |u_n^+-u^+|_p^p+o(1)\ \mbox{as}\ n\to\infty.
\end{aligned}
\]
Then
\[
 \liminf_{n\to\infty}|u_n^+-u^+|_p^p
 \ge S_\infty^{p/(p-2)}.
\]
Using Lemma~\ref{lem:BL} and \eqref{eq:levelsquotient}, we can deduce
\[
 \liminf_{n\to\infty}J(u_n^+)=\liminf_{n\to\infty}\frac{p-2}{2p}|u_n^+|^p_p
 \ge\frac{p-2}{2p}|u^+|_p^p+c_\infty>c_\infty,
\]
which, together with $J(u_n^-)\ge c$, contradicts $d<c+c_\infty$. Namely, the claim is proved.

By Lemma~\ref{lem:fibers}, there exist the unique $s,t>0$
such that $su^+,tu^-\in\mathcal N$.
Hence $su^++tu^-\in\mathcal M$. Note that
\[
 s=\left(\frac{\|u^+\|^2}{|u^+|_p^p}\right)^{1/(p-2)}
 \ \text{and}\
 t=\left(\frac{\|u^-\|^2}{|u^-|_p^p}\right)^{1/(p-2)},
\]
which, combining the claim, indicate $s,t\in(0,1]$.
In view of the weak lower semicontinuity of $L^p(\mathbb R^N)$ norm, we obtain
\[
 d\le J(su^++tu^-)
 =\frac{p-2}{2p}\bigl(s^p|u^+|_p^p+t^p|u^-|_p^p\bigr)\\
 \le\frac{p-2}{2p}|u|_p^p
 \le\liminf_{n\to\infty}\frac{p-2}{2p}|u_n|_p^p=d\ \mbox{as}\ n\to\infty.
\]
Since $u^\pm\ne0$,
we have $s=t=1$, and then $u\in\mathcal M$ and $J(u)=d$.
Moreover,
\[
 \lim_{n\to\infty}\|u_n\|^2
 =\lim_{n\to\infty}|u_n|_p^p=|u|_p^p=\|u\|^2.
\]
Therefore, $u_n\to u$ in $X^1$ as $n\to\infty$.
\end{proof}

We now show that the minimizer of $J$ on $\mathcal M$
is a critical point of $J$ on $X^1$.

\Needspace{5\baselineskip}
\begin{lem}\label{lem:natural}
If $u\in\mathcal M$ and $J(u)=d$, then $J'(u)=0$.
\end{lem}
\begin{proof}
Suppose by contradiction that $J'(u)\ne0$. In view of the continuity of $J'$
and Lemma~\ref{lem:truncation}, there exist $\delta,\lambda>0$
such that
\begin{equation}\label{eq:deformation-bound}
 \|J'(w)\|\ge\lambda
 \ \text{for }\|w-u\|\le3\delta,
\end{equation}
and $w^\pm\ne0$ for $\|w-u\|\le3\delta$.
Let $Q=(1/2,3/2)\times(1/2,3/2)$ and set
$g(s,t)=su^++tu^-$ for $(s,t)\in\bar Q$.
Due to $u^\pm\in\mathcal N$, Lemma~\ref{lem:fibers} and \eqref{eq:signsplitting}, we obtain
\begin{equation}\label{eq:two-fibers}
 J(g(s,t))=J(su^+)+J(tu^-)<J(u)=d
 \ \text{if }(s,t)\ne(1,1).
\end{equation}
Thus,
\begin{equation}\label{eqn:bar-d-strictly-less-than-d}
 \bar d=\max_{(s,t)\in\partial Q}J(g(s,t))<d.
\end{equation}
Choose
\[
 \varepsilon=\min\left\{\frac{d-\bar d}{4},
                         \frac{\lambda\delta}{8}\right\}>0
 \ \text{and}\ S_\delta:=B_\delta(u)=\{w\in X^1:\|w-u\|<\delta\}.
\]
Then $\bar d<d-2\varepsilon$ and $8\varepsilon/\delta\le\lambda$.
It follows from \eqref{eq:deformation-bound} and \cite[Lemma~2.3]{Willem1996} that there exists a deformation
$\eta\in C([0,1]\times X^1,X^1)$ such that
\begin{enumerate}[label=\textup{(\alph*)},leftmargin=2.5em]
\item\label{deform:fixed}
$\eta(1,w)=w$ if
$w\notin J^{-1}([d-2\varepsilon,d+2\varepsilon])\cap S_{2\delta}$;
\item\label{deform:lower}
$\eta(1,J^{d+\varepsilon}\cap S_\delta)\subset J^{d-\varepsilon}$;
\item\label{deform:energy}
$J(\eta(1,w))\le J(w)$ for all $w\in X^1$;
\item\label{deform:distance}
$\|\eta(1,w)-w\|\le\delta$ for all $w\in X^1$.
\end{enumerate}

We claim that
\begin{equation}\label{eq:deformed-max}
 \max_{(s,t)\in\bar Q}J(\eta(1,g(s,t)))<d.
\end{equation}
Indeed, we infer from \eqref{eq:two-fibers} and
\ref{deform:energy} that
$$
 \max_{\{(s,t)\in\bar Q,\ g(s,t)\notin S_\delta\}}
 J(\eta(1,g(s,t)))
 \le\max_{\{(s,t)\in\bar Q,\ g(s,t)\notin S_\delta\}}
 J(g(s,t))<d.
$$
On the other hand, $J(g(s,t))\le d<d+\varepsilon$ for all
$(s,t)\in\bar Q$. By \ref{deform:lower}, we derive
\[
 \max_{\{(s,t)\in\bar Q,\ g(s,t)\in S_\delta\}}
 J(\eta(1,g(s,t)))\le d-\varepsilon<d.
\]
Hence \eqref{eq:deformed-max} holds.

Let $h(s,t)=\eta(1,g(s,t))$ for $(s,t)\in\bar Q$.
Note that $h^\pm(s,t)\neq0$ for all $(s,t)\in\bar Q$. In fact, if $h(s,t)=g(s,t)$,
\[
h^+(s,t)=su^+\neq0\ \mbox{and}\ h^-(s,t)=tu^-\neq0.
\]
Otherwise, the property \ref{deform:fixed} implies that $g(s,t)\in B_{2\delta}(u)$. Then by \ref{deform:distance}, we obtain
\[
\|h(s,t)-u\|
\le \|h(s,t)-g(s,t)\|+\|g(s,t)-u\|
<\delta+2\delta=3\delta.
\]
Consider the maps $\Psi_0,\Psi_1:\bar Q\to\mathbb R^2$ defined by
\[
 \Psi_0(s,t)=\bigl(J'(g(s,t))u^+,J'(g(s,t))u^-\bigr)
\]
and
\[
 \Psi_1(s,t)=\left(
 \frac 1sJ'(h(s,t))h(s,t)^+,
 \frac1tJ'(h(s,t))h(s,t)^-\right).
\]
Both maps are continuous by Lemma~\ref{lem:truncation} and $J\in C^1(X^1,\mathbb R)$. Using \eqref{eq:Jsigns} and
$\|u^\pm\|^2=|u^\pm|_p^p$, we obtain
\[
 \Psi_0(s,t)=\bigl((s-s^{p-1})|u^+|_p^p,
                   (t-t^{p-1})|u^-|_p^p\bigr).
\]
The unique zero of $\Psi_0$ in $\bar Q$ is $(1,1)$ and
$\det D\Psi_0(1,1)=(p-2)^2|u^+|_p^p|u^-|_p^p>0$.
Hence $\deg(\Psi_0,Q,0)=1$.
Moreover, it follows from \eqref{eqn:bar-d-strictly-less-than-d} and \ref{deform:fixed} that
$h=g$ on $\partial Q$, then we derive
\[
 \deg(\Psi_1,Q,0)=\deg(\Psi_0,Q,0)=1.
\]
Therefore, $\Psi_1(s_0,t_0)=0$ for some $(s_0,t_0)\in Q$.
In light of $h^\pm(s_0,t_0)\ne0$, we infer $h(s_0,t_0)\in\mathcal M$.
Following \eqref{eq:deformed-max}, we conclude
\[
 d\le J(h(s_0,t_0))
 \le\max_{(s,t)\in\bar Q}J(\eta(1,g(s,t)))<d,
\]
which is a contradiction. Therefore, $J'(u)=0$.
\end{proof}

To complete the proof of Theorem~\ref{thm:main}~$(i)$, we show that
the inequality $2c\le d$ established in Lemma~\ref{lem:nodal-level} is strict.

\begin{lem}\label{lem:lower}
The nodal level satisfies $2c<d$.
\end{lem}
\begin{proof}
From Lemma~\ref{lem:nodal-level}, $d\ge2c$. Suppose that $d=2c$, and let $u\in\mathcal M$ be the
minimizer of $J$ given by Lemma~\ref{lem:compact}.
In view of $J(u^\pm)\ge c$ and $J(u)=J(u^+)+J(u^-)$, we get $J(u^+)=J(u^-)=c$.
Hence $u^+$ is a critical point of $J$ on $X^1$.
Then Lemma~\ref{lem:regularity} implies $u^+>0$ in $\mathbb R^N\setminus\{0\}$. Combining $u^+u^-=0$ a.e. in $\mathbb R^N$, it follows that $u^-=0$, contradicting $u\in\mathcal M$. Therefore, $d>2c$.
\end{proof}

We now turn to the proof of Theorem~\ref{thm:main}~$(ii)$.
As in the proof of \cite[Theorem~2.2]{BW2003}, we restrict a solution
to a nodal domain and extend the restriction by zero outside the domain.
Using the transformation in Lemma~\ref{lem:groundtransform},
we show that the extension $w$ belongs to $X^1$. Further, we derive $w\in\mathcal N$.

\begin{lem}\label{lem:domain}
Let $u\in X^1$ be a weak solution of \eqref{eq:problem} and $D$ be
a nodal domain of $u$ in $\mathbb R^N\setminus\{0\}$. Set
\[
 w(x)=
 \begin{cases}
  u(x),&x\in D,\\
  0,&x\in\mathbb R^N\setminus D.
 \end{cases}
\]
Then $w\in X^1$ and
\[
 \langle u,w\rangle=\|w\|^2=\int_D|u|^p\mathrm{d}x.
\]
In particular, $w\in\mathcal N$.
\end{lem}
\begin{proof}
Set $v=|x|^{(N-2)/2}u$ and $z=|x|^{(N-2)/2}w=v\mathbf1_D$. We can obtain from Lemmas~\ref{lem:groundtransform} and \ref{lem:regularity} that $v\in\mathcal H\cap C^1(\mathbb R^N\setminus\{0\})$.
Since $D$ is a nodal domain, we have $v=0$ on
$\partial D\setminus\{0\}$.
Fix $x_0\in\mathbb R^N\setminus\{0\}$ and choose $r>0$ such that $\overline{B_r(x_0)}\subset\mathbb R^N\setminus\{0\}$.
Denote $C_r=\max_{x\in\overline{B_r(x_0)}}|\nabla v(x)|<\infty$.
For $x\in B_r(x_0)\cap D$ and $y\in B_r(x_0)\setminus D$, there exists $x_1\in[x,y]\cap\partial D$ such that
\begin{equation}\label{eqn:continuous-uniformly}
|z(x)-z(y)|
=|v(x)-v(x_1)|
\le C_r|x-x_1|
\le C_r|x-y|,
\end{equation}
where we have used $v(x_1)=0$.
If $x,y\in B_r(x_0)\cap D$, $z(x)=v(x)$
and $z(y)=v(y)$, and
if $x,y\in B_r(x_0)\setminus D$, $z(x)=z(y)=0$.
Then the similar estimate \eqref{eqn:continuous-uniformly} holds.
Hence by symmetry, we conclude that
\[
|z(x)-z(y)|
\le C_r|x-y|\ \mbox{for}
\ x,y\in B_r(x_0).
\]
Since $x_0\in\mathbb R^N\setminus\{0\}$ is arbitrary,
it follows from \cite[Section 7.3]{GT} that
\[
z\in W_{\mathrm{loc}}^{1,\infty}
(\mathbb R^N\setminus\{0\})
\subset H_{\mathrm{loc}}^1
(\mathbb R^N\setminus\{0\}).
\]
Then according to \cite[Lemma~7.7]{GT},
\begin{equation}\label{eq:domain-gradient}
 \nabla z=\mathbf1_D\nabla v
 \ \text{a.e. in }\mathbb R^N\setminus\{0\}.
\end{equation}
Therefore,
\[
 \int_{\mathbb R^N}|x|^{2-N}
       \bigl(|\nabla z|^2+z^2\bigr)\mathrm{d}x
 =\int_D|x|^{2-N}\bigl(|\nabla v|^2+v^2\bigr)\mathrm{d}x
 \le\|v\|_{\mathcal H}^2<\infty,
\]
which indicates $z\in\mathcal H$. Then following Lemma~\ref{lem:groundtransform}, we get
$w=|x|^{-(N-2)/2}z\in X^1$.
Applying \eqref{eq:groundtransform-norm} and \eqref{eq:domain-gradient}, we have
$$
\begin{aligned}
 \langle u,w\rangle
 =\frac14\bigl(\|u+w\|^2-\|u-w\|^2\bigr)
 &=\int_{\mathbb R^N}|x|^{2-N}
   \bigl(\nabla v\cdot\nabla z+V(x)vz\bigr)\mathrm{d}x\\
 &=\int_D|x|^{2-N}\bigl(|\nabla v|^2+V(x)v^2\bigr)\mathrm{d}x
 =\|w\|^2.
\end{aligned}
$$
In view of $J'(u)w=0$,
\[
 \|w\|^2
 =\int_{\mathbb R^N}|u|^{p-2}uw\mathrm{d}x
 =\int_D|u|^p\mathrm{d}x>0,
\]
where the last strict inequality holds because $D$ is nonempty and $|u|>0$ in $D$. Owing to the definition of $w$, we know
$\int_D|u|^p\mathrm{d}x=|w|_p^p$. Therefore, $w\in\mathcal N$.
\end{proof}

We use Lemma~\ref{lem:domain} to determine the number of nodal domains
of minimizers of $J$ on $\mathcal M$.

\begin{lem}\label{lem:two-domains}
Every minimizer of $J$ on $\mathcal M$ has exactly two nodal domains
in $\mathbb R^N\setminus\{0\}$.
\end{lem}
\begin{proof}
Let $u\in\mathcal M$ satisfy $J(u)=d$. By Lemmas~\ref{lem:natural}
and \ref{lem:regularity}, $J'(u)=0$ and
$u\in C^1(\mathbb R^N\setminus\{0\})$.
Suppose by contradiction that $u$ has at least three nodal domains.
By Lemma~\ref{lem:domain}, we may set
\[
 u=u_1+u_2+u_3
\]
with $u_i\in X^1\setminus\{0\}$ for $i=1,2,3$ and
\[
 u_1\ge0,\ u_2\le0,\ u_i u_j=0\ \text{a.e. in }\mathbb R^N\ \mbox{for}\ i\neq j.
\]
In light of Lemma \ref{lem:domain}, $u_1,u_2\in\mathcal N$.
It follows from \eqref{eq:groundtransform-norm} and \eqref{eq:domain-gradient} that
\[
 \langle u_1,u_2\rangle
 =\langle u_1,u_3\rangle
 =\langle u_2,u_3\rangle=0.
\]
By $J'(u)u_3=0$, we have
\[
 0=J'(u)u_3=\|u_3\|^2-|u_3|_p^p.
\]
Thus $u_3\in\mathcal N$ and
\[
 J(u_3)=\frac{p-2}{2p}\|u_3\|^2>0.
\]
On the other hand,
$(u_1+u_2)^+=u_1$ and $(u_1+u_2)^-=u_2$. Then $u_1+u_2\in\mathcal M$.
Therefore,
\[
 d\le J(u_1+u_2)=J(u)-J(u_3)<J(u)=d,
\]
which is a contradiction. Hence $u$ has exactly two nodal domains.
\end{proof}

\begin{proof}[Proof of Theorem~\ref{thm:main}]
By Lemmas~\ref{lem:compact} and \ref{lem:natural}, there exists
$u\in\mathcal M$ such that $J(u)=d$ and $J'(u)=0$.
Hence $u$ is a least energy sign-changing solution.
Combining Lemma~\ref{lem:ground}, Lemma~\ref{lem:strict} and Lemma~\ref{lem:lower},
we obtain
\[
 2c<d<c+c_\infty<2c_\infty.
\]
It follows from Lemma~\ref{lem:two-domains} that the solution has
exactly two nodal domains in $\mathbb R^N\setminus\{0\}$.
\end{proof}

\vspace{0.8cm}

\noindent\textbf{\Large Acknowledgements}

\noindent {This research is supported by National Natural Science Foundation of China (No. 12371120).}

\vspace{0.8em}
\noindent\textbf{\Large Data availability}
No data were generated or analysed in this study.

\vspace{0.8em}

\noindent\textbf{\Large Declaration}

\noindent {{\bf Conflict of interest} The authors declare no conflicts of interest.}


\begin{thebibliography}{99}
\addtolength{\itemsep}{-1.5 em}
\setlength{\itemsep}{-5pt}

\bibitem{Agmon1979}
S. Agmon,
On exponential decay of solutions of second order elliptic equations in unbounded domains,
Proceedings of the Pleijel Conference, 1--18, Uppsala, 1979.

\bibitem{Agmon1982}
S. Agmon,
Lectures on Exponential Decay of Solutions of Second-Order Elliptic Equations:
Bounds on Eigenfunctions of $N$-Body Schr\"odinger Operators,
Mathematical Notes, vol.~29, Princeton University Press, Princeton, NJ, 1982.

\bibitem{BW2003}
T. Bartsch, T. Weth,
\textit{A note on additional properties of sign changing solutions to superlinear elliptic equations},
Topol. Methods Nonlinear Anal., {\bf22} (2003), 1--14.

\bibitem{BKS2026}
B. Bieganowski, A. Konysz, S. Secchi,
\textit{Nonlinear Schr\"odinger equations with a critical, inverse-square potential},
\href{https://arxiv.org/abs/2602.16524v2}{\textcolor{black}{arXiv:2602.16524}}.

\bibitem{BS2025}
B. Bieganowski, D. Strzelecki,
\textit{Nonlinear scalar field equations with a critical Hardy potential},
\href{https://arxiv.org/abs/2511.15668v3}{\textcolor{black}{arXiv:2511.15668}}.

\bibitem{BS2026}
B. Bieganowski, D. Strzelecki,
\textit{Note on the multiplicity of solutions for nonlinear scalar field equations with a critical inverse-square potential},
Anal. Math. Phys., {\bf16} (2026), 69.

\bibitem{BGS2013}
C. Bonanno, M. Ghimenti, M. Squassina,
\textit{Soliton dynamics of NLS with singular potentials},
Dyn. Partial Differ. Equ., {\bf10} (2013), 177--207.

\bibitem{BL}
H. Brezis, E. Lieb,
\textit{A relation between pointwise convergence of functions and convergence of functionals},
Proc. Amer. Math. Soc., {\bf88} (1983), 486--490.

\bibitem{DGZ2007}
Y. Deng, Q. Gao, D. Zhang,
\textit{Nodal solutions for Laplace equations with critical Sobolev and Hardy exponents on $\mathbb R^N$},
Discrete Contin. Dyn. Syst., {\bf19} (2007), 211--233.

\bibitem{FMT2007}
V. Felli, E. Marchini, S. Terracini,
\textit{On Schr\"odinger operators with multipolar inverse-square potentials},
J. Funct. Anal., {\bf250} (2007), 265--316.

\bibitem{FT2006}
V. Felli, S. Terracini,
\textit{Elliptic equations with multi-singular inverse-square potentials and critical nonlinearity},
Comm. Partial Differential Equations, {\bf31} (2006), 469--495.

\bibitem{Frank}
R. Frank,
\textit{A simple proof of Hardy--Lieb--Thirring inequalities},
Comm. Math. Phys., {\bf290} (2009), 789--800.

\bibitem{FLS1971}
W. Frank, D. Land, R. Spector,
\textit{Singular potentials},
Rev. Modern Phys., {\bf43} (1971), 36--98.

\bibitem{GT}
D. Gilbarg, N. Trudinger,
Elliptic Partial Differential Equations of Second Order,
second edition, reprint, Classics in Mathematics,
Springer-Verlag, Berlin, 2001.

\bibitem{HW2004}
R. Goodman, P. Holmes, M. Weinstein,
\textit{Strong NLS soliton-defect interactions},
Phys. D, {\bf192} (2004), 215--248.

\bibitem{GM2016}
Q. Guo, J. Mederski,
\textit{Ground states of nonlinear Schr\"odinger equations with sum of periodic and inverse-square potentials},
J. Differential Equations, {\bf260} (2016), 4180--4202.

\bibitem{HS2008}
N. Hirano, N. Shioji,
\textit{Existence of sign-changing solutions for a nonlinear elliptic problem on $\mathbb R^N$ with a Hardy term},
J. Math. Anal. Appl., {\bf339} (2008), 1243--1252.

\bibitem{LLT2021}
G. Li, Y. Li, C. Tang,
\textit{Existence and asymptotic behavior of ground state \mbox{solutions} for Schr\"odinger equations with Hardy potential and Berestycki--Lions type conditions},
\mbox{J. Differential Equations}, {\bf275} (2021), 77--115.

\bibitem{MNN2021}
D. Mukherjee, P. Nam, P. Nguyen,
\textit{Uniqueness of ground state and minimal-mass blow-up solutions for focusing NLS with Hardy potential},
J. Funct. Anal., {\bf281} (2021), 109092.

\bibitem{Struwe2008}
M. Struwe,
Variational Methods: Applications to Nonlinear Partial Differential Equations and Hamiltonian Systems,
fourth edition, Ergeb. Math. Grenzgeb.~(3),
vol.~34, Springer-Verlag, Berlin, 2008.

\bibitem{Suzuki2016}
T. Suzuki,
\textit{Solvability of nonlinear Schr\"odinger equations with some critical singular potential via generalized Hardy--Rellich inequalities},
Funkcial. Ekvac., {\bf59} (2016), 1--34.

\bibitem{TZ2015}
G. Trachanas, N. Zographopoulos,
\textit{Orbital stability for the Schr\"odinger operator involving inverse square potential},
J. Differential Equations, {\bf259} (2015), 4989--5016.

\bibitem{Willem1996}
M. Willem,
Minimax Theorems,
Progr. Nonlinear Differential Equations Appl.,
vol.~24, Birkh\"auser, Boston, 1996.

\bibitem{YZZ2026}
K. Yang, C. Zeng, X. Zhang,
\textit{The uniqueness of the ground state and the dynamics of nonlinear Schr\"odinger equation with inverse square potential},
SIAM J. Math. Anal., {\bf58} (2026), 4077--4131.

\bibitem{Zhou2024}
S. Zhou,
\textit{Infinitely many solutions for Schr\"odinger equations with Hardy potential and Berestycki--Lions conditions},
Open Math., {\bf22} (2024), 20230175.

\end{thebibliography}
\end{document}